\documentclass[11pt]{amsart}
\usepackage[margin=1.1in]{geometry}
\usepackage{amsmath,amssymb,amsthm,mathtools}
\usepackage{enumitem}
\usepackage[colorlinks=true,linkcolor=blue,citecolor=blue]{hyperref}

\numberwithin{equation}{section}
\newtheorem{theorem}{Theorem}[section]
\newtheorem*{theoremA}{Theorem A}
\newtheorem*{theoremB}{Theorem B}
\newtheorem{proposition}[theorem]{Proposition}
\newtheorem{lemma}[theorem]{Lemma}
\newtheorem{corollary}[theorem]{Corollary}
\theoremstyle{definition}
\newtheorem{definition}[theorem]{Definition}
\newtheorem{example}[theorem]{Example}
\newtheorem{question}[theorem]{Question}
\theoremstyle{remark}
\newtheorem{remark}[theorem]{Remark}

\newcommand{\M}{\mathcal{M}}
\newcommand{\D}{\mathcal{D}}
\newcommand{\A}{\mathcal{A}}
\newcommand{\E}{\mathcal{E}}
\newcommand{\Hz}{H_0^\infty}
\newcommand{\re}{\operatorname{Re}}
\newcommand{\Tr}{\operatorname{Tr}}
\newcommand{\nuA}{\nu(\A)}
\newcommand{\T}{\mathcal{T}}

\title[Bohr's inequality for subdiagonal algebras]{Bohr's inequality for subdiagonal algebras}
\author{Sushant Pokhriyal}
\address{JK Lakshmipat University, Jaipur, India}
 \email{sushant.pokhriyal@jklu.edu.in} 
\date{\today}

\begin{document}

\begin{abstract}
Lata and Singh proved a Bohr inequality for the non-commutative Hardy spaces of Arveson's
subdiagonal algebras. We find the best bound in their inequality for every semifinite
subdiagonal algebra $\A$. The bound is $1/(1+2\nu(\A))$, where $\nu(\A)$ is the supremum of
the numerical radii of the contractions in $H_0^\infty$. For $n\times n$ upper triangular
matrices this gives $1/(1+2\cos\frac{\pi}{n+1})$. We also show that $\nu(\A)<1$ if and only if
$H_0^\infty$ is nilpotent, when $e\M e$ is finite dimensional for every projection $e$ of
finite trace in the diagonal algebra. This covers finite dimensional algebras and $B(H)$.
Finally, we find the sharp form of Wiener's inequality $|a_m|\le1-|a_0|^2$ for $3\times3$
upper triangular contractions, and we use it to get sharp Bohr type inequalities.
\end{abstract}

\maketitle

\section{Introduction}

Let $f(z)=\sum_{m=0}^\infty a_mz^m$ be analytic in the unit disc $\mathbb D$ with $|f(z)|\le1$
for all $z\in\mathbb D$. In 1914 Bohr \cite{Bo14} proved that
\begin{equation}\label{eq:bohr}
 \sum_{m=0}^\infty|a_m|r^m\le1\qquad\text{for }0\le r\le\tfrac16 .
\end{equation}
Later M.~Riesz, I.~Schur and F.~Wiener improved $\frac16$ to $\frac13$, and showed that
$\frac13$ cannot be improved. As in \cite{LS22}, we call the largest $r$ for which an
inequality of this type holds the \emph{optimal bound}.

We recall a short proof of the value $\frac13$, since the same proof is used in this paper.
Suppose that $\re f\le1$ and $a_0\ge0$. For $m\ge1$ we have
\[
 a_m=-2\int_0^{2\pi}\bigl(1-\re f(e^{it})\bigr)e^{-imt}\,\frac{dt}{2\pi}.
\]
Since $1-\re f\ge0$ and $|e^{-imt}|=1$, we get $|a_m|\le2(1-a_0)$. Therefore
\[
 \sum_{m=0}^\infty|a_m|r^m\le a_0+2(1-a_0)\frac{r}{1-r},
\]
and the right-hand side is at most $1$ if and only if $r\le\frac13$. So the value $\frac13$
comes from the constant $2$ in the estimate $|a_m|\le2(1-a_0)$. This proof uses only that
$1-\re f\ge0$; it is essentially due to Paulsen and Singh \cite{PS04}.

Bohr's inequality is used in operator theory. Dixon \cite{Di95} used it to construct a Banach
algebra which satisfies the non-unital von Neumann inequality but is not an operator algebra.
Paulsen, Popescu and Singh \cite{PPS02} gave operator theoretic proofs and extensions of the
inequality, and Popescu \cite{Po07} obtained it from Fej\'er's inequality and the
Haagerup--de la Harpe inequality for nilpotent operators \cite{HdlH92}. Kayumov, Ponnusamy and
their coauthors proved many sharp refinements of \eqref{eq:bohr}. For example, if $|a_0|$ is
replaced by $|a_0|^2$, then the optimal bound is $\frac12$ (see \cite{KP18,PVW20} and the
references there). These refinements assume $|f|\le1$ and use Wiener's estimate
$|a_m|\le1-|a_0|^2$.

Lata and Singh \cite{LS22} proved a Bohr inequality for subdiagonal algebras. Subdiagonal
algebras were introduced by Arveson \cite{Ar67}, and they play the role of $H^\infty$. A
simple example is the algebra $\T_n$ of upper triangular $n\times n$ matrices. Here the
diagonal matrices play the role of the constants, the strictly upper triangular matrices play
the role of the functions vanishing at $0$ (this space is denoted by $\Hz$), and the trace
plays the role of the integral. For $x$ in the Hardy space $H^1$ and contractions
$x_1,x_2,\dots$ in $\Hz$, Lata and Singh put
\[
 \alpha_0=\tau(x),\qquad\alpha_m=\tau(xx_m^*)\quad(m\ge1).
\]
For $H^\infty$ and $x_m=z^m$ these are the Taylor coefficients. They proved that if
$\tau(x)\ge0$ and $\re x\le y$ for a self-adjoint $y$, then
\[
 \sum_{m=0}^\infty|\alpha_m|r^m\le\tau(y)\qquad\text{for }0\le r\le\tfrac13,
\]
and that $\frac13$ is optimal for $H^\infty$ and for $B(\ell^2)$. They also showed that the
optimal bound is $\frac12$ for $\T_2$ and $\sqrt2-1$ for $\T_3$, and that it is at most
$n/(3n-2)$ for $\T_n$. The optimal bound for $\T_n$, $n\ge4$, was not known.

In this paper we find the optimal bound for every semifinite subdiagonal algebra. In the
proof above, the constant $2$ comes from $|e^{-imt}|=1$. In the non-commutative case
$e^{-imt}$ is replaced by a contraction $T\in\Hz$, and the norm of $T$ is replaced by its
numerical radius $w(T)=\sup\{|\langle T\xi,\xi\rangle|:\|\xi\|=1\}$. We put
\[
 \nuA=\sup\{w(T):T\in\Hz,\ \|T\|\le1\}.
\]
Our first main result is the following.

\begin{theoremA}
Let $\A$ be a semifinite subdiagonal algebra with $\Hz\neq\{0\}$. Then the optimal bound in the
Bohr inequality of Lata and Singh is
\[
 \frac{1}{1+2\nuA} .
\]
\end{theoremA}

Theorem~A follows from Theorems~\ref{thm:main} and \ref{thm:sharp}. For $H^\infty$ we have
$\nuA=1$, and we get $\frac13$. For $\T_n$ every element of $\Hz$ satisfies $T^n=0$, and the
Haagerup--de la Harpe inequality gives $\nuA=\cos\frac{\pi}{n+1}$. So the optimal bound for
$\T_n$ is
\[
 r_n=\frac{1}{1+2\cos\frac{\pi}{n+1}}
\]
(Corollary~\ref{cor:matrices}). For $n=2,3$ this gives $\frac12$ and $\sqrt2-1$. The table
compares $r_n$ with the upper bound $n/(3n-2)$ of \cite{LS22}.
\[
\begin{array}{c|cccccc}
 n & 2 & 3 & 4 & 5 & 6 & \infty\\ \hline
 r_n & 0.5 & 0.4142 & 0.3820 & 0.3660 & 0.3569 & 1/3\\
 n/(3n-2) & 0.5 & 0.4286 & 0.4 & 0.3846 & 0.375 & 1/3
\end{array}
\]

Next we ask when the optimal bound is larger than $\frac13$, that is, when $\nuA<1$. Let
$k(\A)$ be the smallest $k$ such that every product of $k$ elements of $\Hz$ is zero. Suppose
that $e\M e$ is finite dimensional for every projection $e$ of finite trace in the diagonal
algebra $\D$; for example, $\M$ is finite dimensional or $\M=B(H)$. We show that then
$\nuA=\cos\frac{\pi}{k(\A)+1}$ (Theorem~\ref{thm:typeI}). In particular, $\nuA<1$ if and only if
$\Hz$ is nilpotent. For the proof we use a result of Ji, Ohwada and Saito \cite{JOS98b} (see
also \cite{SW97}): a subdiagonal algebra in a finite dimensional von Neumann algebra is an
algebra of block upper triangular matrices. We give a short proof of this result in the form
we need (Theorem~\ref{thm:classif}). We do not know the answer for type $\mathrm{II}$ algebras.

Our second main result is about Wiener's estimate $|a_m|\le1-|a_0|^2$. This estimate is needed
for the refinements of Kayumov, Ponnusamy and their coauthors. In place of a function with
$|f|\le1$ we take a contraction $x$ in $\T_n$. Let $c_n(a)$ be the best constant in the
inequality $|\tau_n(xT^*)|\le c_n(|\tau_n(x)|)$, where $T$ is a contraction in $\T_n^0$ and
$\tau_n=\frac1n\Tr$. For $n=2$ we get $c_2(a)=\frac12(1-a^2)$, as in the classical case. For
$n=3$ the answer is different.

\begin{theoremB}
Let $x$ be a contraction in $\T_3$ with $|\tau_3(x)|=a$, and let $T$ be a strictly upper
triangular contraction. Then $|\tau_3(xT^*)|\le c_3(a)$, where
\[
 3c_3(a)=\min_{0\le\lambda\le\sqrt2}\Bigl(\sqrt{(1+\lambda^2)(4+\lambda^2)}-3a\lambda\Bigr).
\]
The bound is sharp for every $a\in[0,1]$, and $c_3(a)\le\frac{1}{\sqrt2}(1-a^2)$.
\end{theoremB}

In the classical case and for $n=2$, the extremal functions are M\"obius transforms of the
coordinate function (or of the shift). For $n=3$ the extremal matrices have non-constant
diagonal, and $c_3(a)$ is not a multiple of $1-a^2$ (Theorem~\ref{thm:wiener}). So the sharp
constants in the non-commutative refinements are different from the classical ones. As an
application we get sharp Bohr type inequalities for contractions in $\T_2$ and $\T_3$, with
optimal bounds $\sqrt2-1$, $2-\sqrt2$ and $\frac35$ (Corollary~\ref{cor:bohr-contr}).

The paper is organized as follows. Section~\ref{sec:prelim} contains the preliminaries. In
Section~\ref{sec:main} we prove the coefficient estimate and the Bohr inequality, and in
Section~\ref{sec:optimal} we prove that the bound is optimal. In Section~\ref{sec:nu} we
compute $\nuA$ in examples, and in Section~\ref{sec:typeI} we find $\nuA$ for finite
dimensional and type I algebras. In Section~\ref{sec:wiener} we prove Theorem~B.

\section{Preliminaries}\label{sec:prelim}

Throughout, $\M$ is a von Neumann algebra acting on a Hilbert space $H$, with a normal,
semifinite, faithful trace $\tau$. Let $\D$ be a von Neumann subalgebra of $\M$ such that
$\tau|_\D$ is semifinite, and let $\E:\M\to\D$ be the normal faithful conditional expectation
with $\tau\circ\E=\tau$.

\begin{definition}[\cite{Ar67}]\label{def:subdiag}
A weak$^*$-closed subalgebra $\A$ of $\M$ is called a \emph{subdiagonal algebra} (with respect
to $\E$) if
\begin{enumerate}[label=\textup{(\roman*)}]
\item $\D\subseteq\A$;
\item $\A+\A^*$ is weak$^*$-dense in $\M$;
\item $\E(ab)=\E(a)\E(b)$ for all $a,b\in\A$;
\item $\A\cap\A^*=\D$.
\end{enumerate}
\end{definition}

From now on $\A$ is a subdiagonal algebra and $\Hz=\A\cap\ker\E$. Then $\Hz$ is a two-sided
ideal of $\A$, and every $a\in\A$ can be written as $a=\E(a)+(a-\E(a))$ with $\E(a)\in\D$ and
$a-\E(a)\in\Hz$.

We will use two examples. In the first, $\M=L^\infty(\mathbb T)$ with $\tau(f)=\int f\,dm$,
$\A=H^\infty$, $\D=\mathbb C$ and $\E(f)=\int f\,dm$. Then $\Hz$ is the set of bounded analytic
functions vanishing at $0$. In the second, $\M=M_n(\mathbb C)$, $\A=\T_n$ is the algebra of
upper triangular matrices, $\D$ is the algebra of diagonal matrices, and $\E$ replaces all
entries outside the diagonal by zero. Then $\Hz=\T_n^0$ is the space of strictly upper
triangular matrices.

We write $L^p(\M)$ for the non-commutative $L^p$-spaces of $(\M,\tau)$. The expectation $\E$
extends to a contraction on $L^1(\M)$ with $\tau\circ\E=\tau$. The \emph{Hardy space} $H^1$ is
the closure of $\A\cap L^1(\M)$ in $L^1(\M)$. For $x\in L^1(\M)$ we put $\re x=\frac12(x+x^*)$.

For a projection $e\in\D$, the algebra $e\M e=\{exe:x\in\M\}$ is called a \emph{corner} of
$\M$. It is a von Neumann algebra on $eH$ with unit $e$, and $\tau$ restricts to a trace on
it. We say that the corner has \emph{finite trace} if $\tau(e)<\infty$. For example, if
$\M=M_n(\mathbb C)$ and $e$ is the projection onto the span of some standard basis vectors,
then $e\M e$ is the set of matrices whose nonzero entries lie in the corresponding rows and
columns.

We will use that $\tau(ab)=\tau(ba)$ when $a\in L^1(\M)$ and $b\in\M$, or when
$a,b\in L^2(\M)$, and that $\overline{\tau(a)}=\tau(a^*)$.

The next lemma is due to Lata and Singh. It is the non-commutative form of the fact that
$\int fz^m\,dm=0$ when $f$ is analytic and $m\ge1$.

\begin{lemma}[{\cite[Lemma~4.6]{LS22}}]\label{lem:vanish}
If $x\in H^1$ and $T\in\Hz$, then $\tau(xT)=\tau(Tx)=0$.
\end{lemma}

\begin{proof}
If $x\in\A\cap L^1(\M)$, then $xT\in\A\cap L^1(\M)$, and so
$\tau(xT)=\tau(\E(xT))=\tau(\E(x)\E(T))=0$. The general case follows since
$x\mapsto\tau(xT)$ is continuous on $L^1(\M)$. Also $\tau(Tx)=\tau(xT)$.
\end{proof}

For $T\in B(H)$, the numerical radius of $T$ is $w(T)=\sup\{|\langle T\xi,\xi\rangle|:\|\xi\|=1\}$.
We have $\frac12\|T\|\le w(T)\le\|T\|$ and $w(T^*)=w(T)$. Every state $\varphi$ of $\M$
extends to a state of $B(H)$, and the set of values of the states of $B(H)$ at $T$ is the
closure of the numerical range of $T$ (see \cite{BD71}). Hence
\begin{equation}\label{eq:states}
 |\varphi(T)|\le w(T)\qquad\text{for every state $\varphi$ of $\M$}.
\end{equation}
Since vector states are normal, $w(T)$ is also the supremum of $|\varphi(T)|$ over the normal
states of $\M$. In particular, $w(T)$ does not depend on the faithful normal representation of
$\M$.

\begin{lemma}\label{lem:density}
If $P\in L^1(\M)$, $P\ge0$, and $T\in\M$, then $|\tau(PT)|\le w(T)\,\tau(P)$.
\end{lemma}

\begin{proof}
We may assume that $\tau(P)>0$. Then $\varphi(a)=\tau(P^{1/2}aP^{1/2})/\tau(P)$ is a normal
state of $\M$, and $\tau(PT)=\tau(P^{1/2}TP^{1/2})=\tau(P)\varphi(T)$. Now use
\eqref{eq:states}.
\end{proof}

\begin{definition}\label{def:nu}
For a subdiagonal algebra $\A$ we put
\[
 \nuA=\sup\{\,w(T):T\in\Hz,\ \|T\|\le1\,\}.
\]
\end{definition}

Clearly $0\le\nuA\le1$, and $\nuA=0$ if and only if $\Hz=\{0\}$.

\section{The coefficient estimate and the Bohr inequality}\label{sec:main}

In this section we prove the non-commutative form of the estimate $|a_m|\le2(1-a_0)$, and then
the Bohr inequality.

\begin{proposition}\label{prop:coef}
Let $x\in H^1$ and let $y\in H^1$ be self-adjoint with $\re x\le y$. Put $P=y-\re x$. Then for
every $T\in\Hz$
\begin{enumerate}[label=\textup{(\alph*)}]
\item $\tau(xT^*)=-2\,\tau(PT^*)$, and
\item $|\tau(xT^*)|\le2\,w(T)\bigl(\tau(y)-\re\tau(x)\bigr)\le2\,\nuA\,\|T\|\bigl(\tau(y)-\re\tau(x)\bigr)$.
\end{enumerate}
\end{proposition}

\begin{proof}
By Lemma~\ref{lem:vanish}, $\tau(x^*T^*)=\overline{\tau(Tx)}=0$. Since $y$ is self-adjoint, also
$\tau(yT^*)=\overline{\tau(Ty)}=0$. Therefore
\[
 \tau(xT^*)=\tau\bigl((x+x^*)T^*\bigr)=2\tau\bigl((\re x-y)T^*\bigr)=-2\tau(PT^*),
\]
which is (a). Since $P\ge0$ and $\tau(P)=\tau(y)-\re\tau(x)$, part (b) follows from (a),
Lemma~\ref{lem:density} and the definition of $\nuA$.
\end{proof}

\begin{theorem}\label{thm:main}
Let $x\in H^1$ with $\tau(x)\ge0$, let $y\in H^1$ be self-adjoint with $\re x\le y$, and let
$x_1,x_2,\dots$ be contractions in $\Hz$. Put $\alpha_0=\tau(x)$ and $\alpha_m=\tau(xx_m^*)$ for
$m\ge1$. Then
\begin{equation}\label{eq:majorant}
 \sum_{m=0}^\infty|\alpha_m|r^m\le\alpha_0+2\,\nuA\bigl(\tau(y)-\alpha_0\bigr)\frac{r}{1-r}
 \qquad(0\le r<1).
\end{equation}
In particular,
\[
 \sum_{m=0}^\infty|\alpha_m|r^m\le\tau(y)\qquad\text{for }0\le r\le\frac{1}{1+2\nuA}.
\]
\end{theorem}

\begin{proof}
By Proposition~\ref{prop:coef}(b), $|\alpha_m|\le2\nuA(\tau(y)-\alpha_0)$ for every $m\ge1$.
Summing over $m$ gives \eqref{eq:majorant}. Note that $\tau(y)-\alpha_0=\tau(y-\re x)\ge0$. If
$r\le1/(1+2\nuA)$, then $2\nuA\,r/(1-r)\le1$, so the right-hand side of \eqref{eq:majorant} is
at most $\alpha_0+(\tau(y)-\alpha_0)=\tau(y)$.
\end{proof}

Since $\nuA\le1$, Theorem~\ref{thm:main} contains \cite[Theorem~4.7]{LS22}.

\begin{remark}
The proof gives
$\sum_{m\ge1}|\alpha_m|r^m\le2(\tau(y)-\alpha_0)\sum_{m\ge1}w(x_m)r^m$. So only the numerical
radii of the $x_m$ matter.
\end{remark}

\section{Optimality}\label{sec:optimal}

In this section we show that the bound $1/(1+2\nuA)$ in Theorem~\ref{thm:main} cannot be
improved. We call $(x,y,(x_m))$ \emph{admissible data} if it satisfies the hypotheses of
Theorem~\ref{thm:main}. Let $r(\A)$ be the supremum of all $r\in[0,1)$ such that
$\sum_{m\ge0}|\alpha_m|r^m\le\tau(y)$ for all admissible data. By Theorem~\ref{thm:main},
$r(\A)\ge1/(1+2\nuA)$.

To construct data for which the bound is attained, we have to write a self-adjoint element as
$q+q^*$ with $q\in H^1$. In general this cannot be done in $L^1(\M)$, so we work in a corner of
finite trace, where we can use $L^2$.

\begin{lemma}\label{lem:corner}
Let $e\in\D$ be a projection with $\tau(e)<\infty$.
\begin{enumerate}[label=\textup{(\alph*)}]
\item If $T\in\Hz$, then $eTe\in\Hz$.
\item $\nuA=\sup\{w(eTe):e\in\D$ a projection with $\tau(e)<\infty$, $T\in\Hz$, $\|T\|\le1\}$.
\item If $Q=Q^*\in e\M e$ and $\E(Q)=0$, then there is $q\in H^1$ with $q=eqe$, $\E(q)=0$
and $Q=q+q^*$.
\end{enumerate}
\end{lemma}

\begin{proof}
(a) Since $e\in\D\subseteq\A$, we have $eTe\in\A$, and $\E(eTe)=e\E(T)e=0$.

(b) By (a), the right-hand side is at most $\nuA$. Conversely, let $T\in\Hz$ be a
contraction. Since $\tau$ is semifinite on $\D$, there is an increasing family $(e_i)$ of
projections of finite trace in $\D$ with $e_i\to1$ strongly. Then $e_iTe_i\to T$ strongly, so
$\langle e_iTe_i\xi,\xi\rangle\to\langle T\xi,\xi\rangle$ for every $\xi\in H$. Hence
$|\langle T\xi,\xi\rangle|\le\sup_iw(e_iTe_i)$ for every unit vector $\xi$, that is,
$w(T)\le\sup_iw(e_iTe_i)$.

(c) Let $K=L^2(e\M e)$ with the inner product $\langle a,b\rangle=\tau(ab^*)$. Since
$\tau(e)<\infty$, we have $e\M e\subseteq K$, and $e\M e$ is dense in $K$. Let
\[
 K_+=\overline{e\Hz e},\qquad K_0=L^2(e\D e),\qquad K_-=K_+^*.
\]
We show that $K=K_+\oplus K_0\oplus K_-$.

For $a,b\in e\Hz e$ and $d\in e\D e$ we have $\langle a,d\rangle=\tau(\E(a)d^*)=0$,
$\langle d,b^*\rangle=\tau(d\E(b))=0$ and $\langle a,b^*\rangle=\tau(\E(a)\E(b))=0$. So
$K_+$, $K_0$ and $K_-$ are mutually orthogonal.

Let $\zeta\in K$ be orthogonal to $K_+$, $K_0$ and $K_-$. Then $\tau(a\zeta^*)=0$ for all $a$ in
$e\Hz e+e\D e+(e\Hz e)^*=e(\A+\A^*)e$. Since $\zeta^*\in L^2(e\M e)\subseteq L^1(e\M e)$, the
functional $a\mapsto\tau(a\zeta^*)$ is weak$^*$-continuous on $e\M e$. Also $e(\A+\A^*)e$ is
weak$^*$-dense in $e\M e$. So $\tau(a\zeta^*)=0$ for all $a\in e\M e$. Since $e\M e$ is dense in
$K$, we get $\zeta=0$. This proves $K=K_+\oplus K_0\oplus K_-$.

Now $Q\in K$, and $\langle Q,d\rangle=\tau(\E(Q)d^*)=0$ for $d\in e\D e$. So $Q=q+p^*$ with
$q,p\in K_+$. Since $Q=Q^*=p+q^*$, we get $p=q$, so $Q=q+q^*$. It remains to show that
$q\in H^1$. Choose $q_j\in e\Hz e$ with $\|q-q_j\|_2\to0$. Then $q_j\in\A\cap L^1(\M)$, and
by H\"older's inequality
\[
 \|q-q_j\|_1=\|e(q-q_j)\|_1\le\tau(e)^{1/2}\|q-q_j\|_2\to0 .
\]
So $q\in H^1$, and $\E(q)=0$ since $\E$ is continuous on $L^1(\M)$.
\end{proof}

\begin{theorem}\label{thm:sharp}
If $\Hz=\{0\}$, then $\alpha_m=0$ for all $m\ge1$ and $r(\A)=1$. If $\Hz\neq\{0\}$, then
$r(\A)=1/(1+2\nuA)$. More precisely, for every $r\in\bigl(1/(1+2\nuA),1\bigr)$ there are
admissible data with $\tau(x)=0$, $\tau(y)=1$ and $x_m=x_1$ for all $m$, such that
$\sum_{m\ge0}|\alpha_m|r^m>1$.
\end{theorem}

\begin{proof}
Fix such an $r$, and choose $\delta\in(0,\nuA)$ such that $2(\nuA-\delta)\frac{r}{1-r}>1$.

By Lemma~\ref{lem:corner}(a),(b), there are a projection $e\in\D$ with $\tau(e)<\infty$ and a
contraction $T\in\Hz$ such that $T_e=eTe\in\Hz$ and $w(T_e)>\nuA-\delta$. Since $T_e=eT_ee$, we
have $\langle T_e\xi,\xi\rangle=\langle T_e(e\xi),e\xi\rangle$, so $w(T_e)$ is the supremum of
$|\langle T_e\xi,\xi\rangle|$ over unit vectors $\xi\in eH$. Choose a unit vector $\xi\in eH$
with $|\langle T_e^*\xi,\xi\rangle|=|\langle T_e\xi,\xi\rangle|>\nuA-\delta$. The state
$\varphi(a)=\langle a\xi,\xi\rangle$ is a normal state of $e\M e$, so $\varphi=\tau(P\,\cdot\,)$
for some $0\le P\in L^1(e\M e)$ with $\tau(P)=1$. Thus $|\tau(PT_e^*)|>\nuA-\delta$.

We may assume that $P$ is bounded. Indeed, let $P_j=P\chi_{[0,j]}(P)$, where $\chi_{[0,j]}(P)$
is a spectral projection of $P$. Then $0\le P_j\le P$, $P_j\in e\M e$, and
$\|P-P_j\|_1=\tau(P\chi_{(j,\infty)}(P))\to0$ since $\tau$ is normal. So $P_j/\tau(P_j)\to P$ in
$L^1(\M)$. Since $|\tau((P-P')T_e^*)|\le\|P-P'\|_1$, we can replace $P$ by $P_j/\tau(P_j)$ for
large $j$. So we may assume that $P\in e\M e$, $P\ge0$, $\tau(P)=1$ and
\[
 |\tau(PT_e^*)|>\nuA-\delta .
\]

Now put $y=\E(P)$ and $Q=P-\E(P)$. Then $y\ge0$, $y\in e\D e\subseteq\A\cap L^1(\M)\subseteq
H^1$, and $\tau(y)=\tau(P)=1$. The element $Q\in e\M e$ is self-adjoint and $\E(Q)=0$, so by
Lemma~\ref{lem:corner}(c) there is $q\in H^1$ with $\E(q)=0$ and $Q=q+q^*$. Let $x=-2q$. Then
$x\in H^1$, $\tau(x)=-2\tau(\E(q))=0$ and $\re x=-Q$, so $y-\re x=P\ge0$. Let $x_m=T_e$ for all
$m\ge1$. Then $(x,y,(x_m))$ are admissible data, and Proposition~\ref{prop:coef}(a) gives
\[
 |\alpha_m|=|\tau(xT_e^*)|=2|\tau(PT_e^*)|>2(\nuA-\delta)\qquad(m\ge1).
\]
Therefore
\[
 \sum_{m=0}^\infty|\alpha_m|r^m>2(\nuA-\delta)\frac{r}{1-r}>1=\tau(y).
\]
This completes the proof.
\end{proof}

\begin{remark}
In the classical case, the functions which show that $\frac13$ is sharp have $a_0$ close to
$1$. Here, at $r=1/(1+2\nuA)$ the right-hand side of \eqref{eq:majorant} equals $\tau(y)$ for
\emph{every} value of $\alpha_0$. For this reason we could take $\alpha_0=0$ above.
\end{remark}

\section{Computing \texorpdfstring{$\nu(\A)$}{nu(A)}}\label{sec:nu}

By Theorems~\ref{thm:main} and \ref{thm:sharp}, it is enough to compute $\nuA$. In this
section we compute it for some classes of algebras.

\begin{proposition}\label{prop:nu}
\begin{enumerate}[label=\textup{(\alph*)}]
\item If $\Hz$ contains a contraction of spectral radius $1$, then $\nuA=1$ and
$r(\A)=\frac13$.
\item If $T^k=0$ for every $T\in\Hz$, then $\nuA\le\cos\frac{\pi}{k+1}$, and so
$r(\A)\ge1/(1+2\cos\frac{\pi}{k+1})$.
\item Suppose there are mutually orthogonal nonzero projections $f_1,\dots,f_k\in\M$ and
partial isometries $v_i\in\Hz$ with $v_iv_i^*=f_i$ and $v_i^*v_i=f_{i+1}$ for
$1\le i\le k-1$. Then $\nuA\ge\cos\frac{\pi}{k+1}$.
\end{enumerate}
\end{proposition}

\begin{proof}
(a) Let $T$ be a contraction in $\Hz$ with spectral radius $1$. The spectrum of $T$ is
contained in the closure of its numerical range, so $w(T)\ge1$. Hence $\nuA=1$, and
$r(\A)=\frac13$ by Theorem~\ref{thm:sharp}.

(b) By the Haagerup--de la Harpe inequality \cite{HdlH92}, if $T^k=0$ then
$w(T)\le\|T\|\cos\frac{\pi}{k+1}$. The bound for $r(\A)$ follows from Theorem~\ref{thm:main}.

(c) Let $T=\sum_{i=1}^{k-1}v_i$. Then $T\in\Hz$. For $j=1,\dots,k$ let
$U_j=v_{j-1}^*\cdots v_1^*$, with $U_1=f_1$. Then $U_j$ is a unitary map from $f_1H$ onto
$f_jH$. Since $v_i=v_if_{i+1}$ and the $f_j$ are mutually orthogonal, $v_iU_j=0$ for
$j\neq i+1$, and $v_{j-1}U_j=U_{j-1}$. So $TU_1=0$ and $TU_j=U_{j-1}$ for $j\ge2$. Also $T=0$ on
the orthogonal complement of $(f_1+\dots+f_k)H$. Identify $(f_1+\dots+f_k)H$ with
$\mathbb C^k\otimes f_1H$ by the unitary map $e_j\otimes h\mapsto U_jh$. Then $T$ becomes
$S_k\otimes1$, where $S_k$ is the $k\times k$ matrix with ones on the superdiagonal and zeros
elsewhere. Hence $\|T\|=1$ and $w(T)=w(S_k)$.

We compute $w(S_k)$. We have $w(S_k)=\max_\theta\lambda_{\max}\bigl(\re(e^{i\theta}S_k)\bigr)$,
where $\lambda_{\max}$ is the largest eigenvalue. Let
$V_\theta=\mathrm{diag}(1,e^{i\theta},\dots,e^{i(k-1)\theta})$. Then
$V_\theta S_kV_\theta^*=e^{-i\theta}S_k$, so every $\re(e^{i\theta}S_k)$ is unitarily equivalent
to $\re S_k$. The matrix $\re S_k$ is tridiagonal with zeros on the diagonal and $\frac12$ on
the two neighbouring diagonals. Its eigenvalues are $\cos\frac{j\pi}{k+1}$, $j=1,\dots,k$, with
eigenvectors $\bigl(\sin\frac{ij\pi}{k+1}\bigr)_{i=1}^k$; this follows from
$\sin(i-1)\varphi+\sin(i+1)\varphi=2\cos\varphi\sin i\varphi$. Hence $w(S_k)=\cos\frac{\pi}{k+1}$.
\end{proof}

In the next example we use part (a) to get the known value $\frac13$. In
Example~\ref{ex:nest} we use parts (b) and (c) to compute $\nuA$ for block upper triangular
matrices.

\begin{example}[Algebras with $\nu(\A)=1$]\label{ex:l2}
In each of the following cases $\Hz$ contains a contraction of spectral radius $1$, so
$\nuA=1$ and $r(\A)=\frac13$ by Proposition~\ref{prop:nu}(a).
\begin{enumerate}[label=\textup{(\roman*)}]
\item $\M=L^\infty(\mathbb T)$, $\A=H^\infty$ and $\tau(f)=\int f\,dm$: the function
$z\in\Hz$ is unitary. Here Theorem~\ref{thm:main} is Bohr's inequality for functions with
$\re f\le1$.
\item $\A=H^\infty\bar\otimes\mathcal N\subseteq L^\infty(\mathbb T)\bar\otimes\mathcal N$
(operator valued analytic functions): $z\otimes1\in\Hz$ is unitary.
\item $\M=B(\ell^2(\mathbb N))$ with its usual trace, $\A$ the upper triangular operators with
respect to the standard basis $(e_j)$, and $\D$ the diagonal operators: the backward shift
$S^*e_j=e_{j-1}$ lies in $\Hz$ and has spectral radius $1$. This value was found by Lata and
Singh \cite{LS22}.
\end{enumerate}
\end{example}

\begin{example}[Block upper triangular matrices]\label{ex:nest}
Let $\mathbb C^N=V_1\oplus\cdots\oplus V_k$ with every $V_i\neq0$, and let $\M=M_N(\mathbb C)$
with the usual trace. Let $\A$ be the algebra of block upper triangular matrices with respect
to this decomposition, $\D$ the algebra of block diagonal matrices, and $\E$ the map which keeps
the diagonal blocks and replaces the other blocks by zero.

We check that $\A$ is subdiagonal. Clearly $\D\subseteq\A$. Every matrix is the sum of a block
upper triangular matrix and a block lower triangular matrix, so $\A+\A^*=\M$. The diagonal
blocks of a product of two block upper triangular matrices are the products of their diagonal
blocks, so $\E$ is multiplicative on $\A$. A matrix which is both block upper triangular and
block lower triangular is block diagonal, so $\A\cap\A^*=\D$.

The space $\Hz=\A\cap\ker\E$ is the set of strictly block upper triangular matrices. Such a
matrix maps $V_j$ into $V_1\oplus\cdots\oplus V_{j-1}$, so a product of $k$ of them is zero. In
particular, $T^k=0$ for every $T\in\Hz$.

Choose unit vectors $u_i\in V_i$, and put $f_i=u_iu_i^*$ and $v_i=u_iu_{i+1}^*$. Then
$v_iv_i^*=f_i$ and $v_i^*v_i=f_{i+1}$, and $v_i\in\Hz$ since $v_i$ maps $V_{i+1}$ into $V_i$.
So parts (b) and (c) of Proposition~\ref{prop:nu} give
\[
 \nuA=\cos\frac{\pi}{k+1},\qquad r(\A)=\frac{1}{1+2\cos\frac{\pi}{k+1}} .
\]
This does not depend on the sizes of the blocks. The same is true for
$\A\otimes\mathcal N\subseteq M_N(\mathbb C)\otimes\mathcal N$, where $\mathcal N$ is a finite
von Neumann algebra.
\end{example}

Taking all blocks of size one in Example~\ref{ex:nest}, we get the answer to the question of
Lata and Singh.

\begin{corollary}\label{cor:matrices}
The optimal bound for the algebra of upper triangular $n\times n$ matrices is
\[
 r_n=\frac{1}{1+2\cos\frac{\pi}{n+1}} .
\]
In particular $r_2=\frac12$, $r_3=\sqrt2-1$, $r_4=\frac{3-\sqrt5}{2}$,
$r_5=\frac{\sqrt3-1}{2}$, and $r_n$ decreases to $\frac13$ as $n\to\infty$.
\end{corollary}

For $n=2$ and $n=3$ these are the values found in \cite{LS22}. For $n\ge3$ they are strictly
smaller than the upper bound $n/(3n-2)$ given there.

\begin{remark}
In \cite[Remark~4.10]{LS22} Lata and Singh consider another version for $M_n(\mathbb C)$, in
which the $x_m$ are arbitrary contractions with some trace-orthogonality conditions. There the
optimal bound is $\frac13$ for every $n$. This agrees with our results, since without the
triangular structure the contractions need not be nilpotent.
\end{remark}

\section{Finite dimensional and type I algebras}\label{sec:typeI}

In this section we show that, when the corners of finite trace are finite dimensional,
$\nuA<1$ if and only if $\Hz$ is nilpotent, and we compute $\nuA$.

For a subalgebra $\mathcal B$ of $\M$ and $m\ge1$, let $\mathcal B^m$ be the linear span of all
products $b_1\cdots b_m$ with $b_i\in\mathcal B$. The \emph{nilpotency index} of $\Hz$ is
\[
 k(\A)=\min\{k\ge1:(\Hz)^k=\{0\}\}\in\{1,2,\dots\}\cup\{\infty\}.
\]
So $k(\A)=1$ if and only if $\Hz=\{0\}$. We use the convention $\cos\frac{\pi}{\infty+1}=1$. By
the Nagata--Higman theorem \cite{Na52,Hig56}, if every $T\in\Hz$ satisfies $T^n=0$ for a fixed
$n$, then $k(\A)\le2^n-1$. So the elements of $\Hz$ are nilpotent of bounded index if and only
if $k(\A)<\infty$.

\begin{proposition}\label{prop:findim}
If $\M$ is finite dimensional, then every element of $\Hz$ is nilpotent. Consequently
$\nuA\le\cos\frac{\pi}{k+1}<1$ and $r(\A)>\frac13$, where $k$ is the largest nilpotency index of
an element of $\Hz$ (with $k=1$ if $\Hz=\{0\}$).
\end{proposition}

\begin{proof}
Write $\M=\bigoplus_jM_{n_j}(\mathbb C)$ and $\tau=\sum_jw_j\Tr_j$ with $w_j>0$. Let $T\in\Hz$.
For $m\ge1$ we have $T^m\in\Hz$, so $\tau(T^m)=\tau(\E(T^m))=0$. Write $T=\bigoplus_jT_j$ with
$T_j\in M_{n_j}(\mathbb C)$. Then $\Tr_j(T_j^m)$ is the sum of the $m$-th powers of the
eigenvalues of $T_j$, counted with multiplicity. Collecting equal eigenvalues, we get
\[
 0=\tau(T^m)=\sum_jw_j\Tr_j(T_j^m)=\sum_{i=1}^Nc_i\lambda_i^m\qquad(m\ge1),
\]
where $\lambda_1,\dots,\lambda_N$ are the distinct nonzero eigenvalues of the $T_j$, and each
$c_i>0$. Suppose that $N\ge1$. The equations for $m=1,\dots,N$ say that $Vc=0$, where
$c=(c_1,\dots,c_N)$ and $V$ is the $N\times N$ matrix with entries $\lambda_i^m$. But
$\det V=\lambda_1\cdots\lambda_N\prod_{i<i'}(\lambda_{i'}-\lambda_i)\neq0$, so $c=0$, which is
not possible. Hence $N=0$. So each $T_j$ has only the eigenvalue $0$, hence $T_j^{n_j}=0$, and
$T$ is nilpotent of index at most $\max_jn_j$. The rest follows from
Proposition~\ref{prop:nu}(b).
\end{proof}

We now show that the bound in Proposition~\ref{prop:findim} is attained. For this we need the
structure of subdiagonal algebras in finite dimensions. Ji, Ohwada and Saito \cite{JOS98b}
proved that a subalgebra $\mathfrak U$ of a finite dimensional von Neumann algebra $\M$ with
$\mathfrak U+\mathfrak U^*=\M$ is a nest subalgebra. We need the result in the following form,
which also describes $\D$, $\E$ and the number of blocks, so we give a proof. The dimension
count is similar to the one used by Saito and Watatani \cite{SW97}.

\begin{theorem}[cf.~\cite{JOS98b}]\label{thm:classif}
Let $\M$ be finite dimensional, and let $\A$ be a subdiagonal algebra of $\M$. Then the centre
of $\M$ is contained in $\D$. Moreover, if $z$ is a minimal central projection, so that
$z\M\cong M_n(\mathbb C)$, then there is an orthogonal decomposition
$\mathbb C^n=U_1\oplus\cdots\oplus U_k$ into nonzero subspaces, with $k=k(z\A)$, such that
$z\A$ is the algebra of block upper triangular matrices, $z\D$ the algebra of block diagonal
matrices, and $\E|_{z\M}$ the block diagonal compression.
\end{theorem}

\begin{proof}
Consider $\M$ with the inner product $\langle a,b\rangle=\tau(ab^*)$. Let $a,b\in\Hz$ and
$d\in\D$. Since $\tau=\tau\circ\E$ and $\E$ is multiplicative on $\A$,
\[
 \langle a,d\rangle=\tau(\E(a)d^*)=0,\qquad \langle d,b^*\rangle=\tau(d\E(b))=0,\qquad
 \langle a,b^*\rangle=\tau(\E(a)\E(b))=0 .
\]
So $\Hz$, $\D$ and $(\Hz)^*$ are mutually orthogonal. Their sum is $\A+\A^*$, which is equal to
$\M$ since $\M$ is finite dimensional. Hence
\begin{equation}\label{eq:dim}
 \dim\M=\dim\D+2\dim\Hz .
\end{equation}
Also, $\E$ is the identity on $\D$ and is zero on $\Hz$ and on $(\Hz)^*$. So $\E$ is the
orthogonal projection of $\M$ onto $\D$.

The space $\Hz$ is an algebra, and by Proposition~\ref{prop:findim} all its elements are
nilpotent. By Levitzki's theorem (see \cite[Chapter~2]{RR00}), an algebra of nilpotent matrices
can be put in strictly upper triangular form. So every product of sufficiently many elements
of $\Hz$ is zero, that is, $k(\A)<\infty$.

Next we show that the centre of $\M$ is contained in $\D$. Let $c$ be central and $b\in\Hz$.
Since $b$ is nilpotent and commutes with $c$, the matrices $cb$ and $cb^*$ are nilpotent, so
their traces are zero. Thus $\langle c,b\rangle=\tau(cb^*)=0$ and $\langle c,b^*\rangle=\tau(cb)=0$.
So $c$ is orthogonal to $\Hz$ and to $(\Hz)^*$, and hence $c\in\D$.

Let $z$ be a minimal central projection. Then $z\in\D$, so $\E(za)=z\E(a)$ for all $a\in\M$. We
check that $z\A$ is a subdiagonal algebra of $z\M$ with diagonal $z\D$ and expectation
$\E|_{z\M}$. We have $z\D\subseteq z\A$ and $z\A+(z\A)^*=z(\A+\A^*)=z\M$. The map $\E$ is
multiplicative on $z\A$. Finally, $z\A\cap(z\A)^*\subseteq\A\cap\A^*\cap z\M=z\D$. Therefore it
is enough to prove the theorem when $\M=M_n(\mathbb C)$ and $\tau=w\Tr$ for some $w>0$.

Let $k=k(\A)$. Put $V_0=\mathbb C^n$, and for $m\ge1$ let $V_m$ be the span of all vectors
$T_1\cdots T_m\xi$ with $T_i\in\Hz$ and $\xi\in\mathbb C^n$. Then
\[
 V_{m+1}=\operatorname{span}\Hz V_m\subseteq V_m
\]
and $V_k=0$. If $V_{m+1}=V_m$ for some $m<k$, then
$V_{m+2}=\operatorname{span}\Hz V_{m+1}=\operatorname{span}\Hz V_m=V_{m+1}$, and so on, so
$V_m=V_k=0$. But $V_{k-1}\neq0$, since some product of $k-1$ elements of $\Hz$ is not zero.
Therefore
\[
 \mathbb C^n=V_0\supsetneq V_1\supsetneq\cdots\supsetneq V_{k-1}\supsetneq V_k=0 .
\]
Since $\Hz$ is an ideal of $\A$, every element of $\A$ maps each $V_m$ into $V_m$, and every
element of $\Hz$ maps $V_m$ into $V_{m+1}$.

Let
\[
 U_1=V_{k-1},\quad U_2=V_{k-2}\ominus V_{k-1},\quad\dots,\quad U_k=V_0\ominus V_1 .
\]
These subspaces are nonzero and mutually orthogonal, and $V_m=U_1\oplus\cdots\oplus U_{k-m}$. We
write matrices as block matrices with respect to $\mathbb C^n=U_1\oplus\cdots\oplus U_k$. Then:
\begin{itemize}
\item every $T\in\Hz$ is strictly block upper triangular, since $T$ maps $V_m$ into $V_{m+1}$,
that is, $T$ maps $U_j$ into $U_1\oplus\cdots\oplus U_{j-1}$;
\item every $d\in\D$ is block diagonal, since $d$ and $d^*$ are in $\A$, so both map each $V_m$
into $V_m$, and hence $d$ maps each $U_j$ into $U_j$.
\end{itemize}

Let $\mathcal B$ be the space of block diagonal matrices and $\mathcal R$ the space of strictly
block upper triangular matrices. Every matrix is the sum of its strictly upper part, its
diagonal blocks and its strictly lower part, so $n^2=\dim\mathcal B+2\dim\mathcal R$. We have
shown that $\D\subseteq\mathcal B$ and $\Hz\subseteq\mathcal R$. By \eqref{eq:dim},
\[
 n^2=\dim\D+2\dim\Hz\le\dim\mathcal B+2\dim\mathcal R=n^2 .
\]
Hence $\D=\mathcal B$ and $\Hz=\mathcal R$, and so $\A=\D+\Hz$ is the algebra of all block upper
triangular matrices. Since $\E$ is the orthogonal projection onto $\D=\mathcal B$, it keeps the
diagonal blocks and replaces the other blocks by zero.
\end{proof}

\begin{corollary}\label{cor:findim}
If $\M$ is finite dimensional and $\Hz\neq\{0\}$, then
\[
 \nuA=\cos\frac{\pi}{k(\A)+1}\qquad\text{and}\qquad r(\A)=\frac{1}{1+2\cos\frac{\pi}{k(\A)+1}} .
\]
\end{corollary}

\begin{proof}
By Theorem~\ref{thm:classif}, $\A=\bigoplus_zz\A$, where each $z\A$ is a block upper triangular
algebra with $k_z=k(z\A)$ blocks, and $k(\A)=\max_zk_z$. A contraction
$T=\bigoplus_zT_z\in\Hz$ has $w(T)=\max_zw(T_z)$. So by Example~\ref{ex:nest},
$\nuA=\max_z\cos\frac{\pi}{k_z+1}=\cos\frac{\pi}{k(\A)+1}$. (A summand with $k_z=1$ gives
$\cos\frac\pi2=0$.) The formula for $r(\A)$ follows from Theorem~\ref{thm:sharp}.
\end{proof}

\begin{theorem}\label{thm:typeI}
Suppose that $e\M e$ is finite dimensional for every projection $e\in\D$ with $\tau(e)<\infty$.
Then
\[
 \nuA=\cos\frac{\pi}{k(\A)+1} .
\]
In particular, $\nuA<1$ if and only if $\Hz$ is nilpotent, and if $\Hz\neq\{0\}$, then
$r(\A)=1/(1+2\cos\frac{\pi}{k(\A)+1})$.
\end{theorem}

\begin{proof}
Let $e\in\D$ be a projection with $\tau(e)<\infty$. We first show that $e\A e$ is a subdiagonal
algebra of $e\M e$ with diagonal $e\D e$, expectation $\E|_{e\M e}$ and trace $\tau|_{e\M e}$.
We have $e\D e\subseteq e\A e$. The space $e\A e+(e\A e)^*=e(\A+\A^*)e$ is dense in $e\M e$, so it
is equal to $e\M e$, since $e\M e$ is finite dimensional. The map $\E$ is multiplicative on
$e\A e$ since $e\in\A$. Finally, $e\A e\cap(e\A e)^*\subseteq\A\cap\A^*\cap e\M e=e\D e$.

By Lemma~\ref{lem:corner}(a), the space $H_0^\infty$ of $e\A e$ is $e\Hz e$. Let $k_e$ be its
nilpotency index. By Corollary~\ref{cor:findim},
\[
 \nu(e\A e)=\cos\frac{\pi}{k_e+1}.
\]
By Lemma~\ref{lem:corner}(b), $\nuA$ is the supremum of the numbers $\nu(e\A e)$. So it is
enough to show that $\sup_ek_e=k(\A)$.

Since $e\Hz e\subseteq\Hz$, every product of $k(\A)$ elements of $e\Hz e$ is zero, so
$k_e\le k(\A)$. Conversely, suppose that $T_1\cdots T_m\neq0$ for some $T_1,\dots,T_m\in\Hz$.
Since $\tau$ is semifinite on $\D$, there are projections $e$ of finite trace in $\D$ which
increase strongly to $1$. Then $(eT_1e)(eT_2e)\cdots(eT_me)\to T_1\cdots T_m$ strongly. So for
some $e$ the product $(eT_1e)\cdots(eT_me)$ is not zero, that is, $k_e>m$. Hence
$\sup_ek_e=k(\A)$. This also holds when $k(\A)=\infty$, and then $\nuA=1$.

Finally, $\nuA<1$ if and only if $k(\A)<\infty$, that is, if and only if $\Hz$ is nilpotent.
The formula for $r(\A)$ follows from Theorem~\ref{thm:sharp}.
\end{proof}

\begin{example}
The hypothesis of Theorem~\ref{thm:typeI} holds for $\M=B(H)$ with its usual trace, since
projections of finite trace have finite rank. (By \cite{JOS98a}, every subdiagonal algebra of
$B(H)$ is a nest algebra with an atomic nest. Theorem~\ref{thm:typeI} gives $\nuA$, and hence
the optimal bound, in terms of the nilpotency index of $\Hz$.) The hypothesis also holds for
finite direct sums of such factors, and for $\M=\bigoplus_jB(H_j)$ with
$\tau=\sum_jw_j\Tr_j$ and $\inf_jw_j>0$. For the upper triangular operators on $\ell^2$
(Example~\ref{ex:l2}(iii)) we have $k(\A)=\infty$, and we get $r(\A)=\frac13$ again.
\end{example}

We do not know what happens when the corners of finite trace are infinite dimensional.

\begin{question}\label{q:typeII}
Is $\nuA=\cos\frac{\pi}{k(\A)+1}$ for every subdiagonal algebra, in particular for subdiagonal
algebras in von Neumann algebras of type $\mathrm{II}$? Equivalently, if $\Hz$ is not
nilpotent, is $\nuA=1$?
\end{question}

\begin{remark}
The known examples of type $\mathrm{II}_1$ agree with a positive answer. For analytic crossed
products, $\Hz$ contains a unitary, so $\nuA=1$.
For the dyadic upper triangular algebra in the hyperfinite $\mathrm{II}_1$ factor (the
weak$^*$-closure of $\bigcup_n\T_{2^n}$, where $\T_{2^n}$ is the upper triangular algebra of
$M_{2^n}(\mathbb C)$ and $M_{2^n}\subseteq M_{2^{n+1}}$ via $x\mapsto x\otimes1$ with the
lexicographic order), $\Hz$ contains the strictly upper triangular part of every $\T_{2^n}$,
so $\nuA\ge\cos\frac{\pi}{2^n+1}\to1$. In general the corners $e\M e$ are not finite
dimensional, so Theorem~\ref{thm:classif} cannot be used, and a non-nilpotent $\Hz$ might
consist of quasinilpotent elements.
\end{remark}

\section{A sharp non-commutative Wiener inequality}\label{sec:wiener}

In the previous sections we assumed $\re x\le y$, which corresponds to $\re f\le1$. In this
section we assume that $x$ is a contraction, which corresponds to $|f|\le1$, and we find the
analogue of Wiener's estimate $|a_m|\le1-|a_0|^2$ for $2\times2$ and $3\times3$ upper
triangular matrices.

Let $\M=M_n(\mathbb C)$, let $\T_n$ be the algebra of upper triangular matrices, let $\T_n^0$ be
the space of strictly upper triangular matrices, and let $\tau_n=\frac1n\Tr$. Then
$|\tau_n(x)|\le1$ if $\|x\|\le1$. For $0\le a\le1$ put
\[
 c_n(a)=\sup\bigl\{|\tau_n(xT^*)|:x\in\T_n,\ \|x\|\le1,\ |\tau_n(x)|=a,\ T\in\T_n^0,\ \|T\|\le1\bigr\}.
\]
Replacing $x$ by $e^{i\theta}x$, we may assume that $\tau_n(x)=a\ge0$. Since
$\re(e^{i\theta}x)\le1$, Proposition~\ref{prop:coef} with $y=1$ gives
$c_n(a)\le2\nu_n(1-a)$, where $\nu_n=\cos\frac{\pi}{n+1}$. In the classical case the sharp bound
is $1-a^2$.

In this section $S$ is the matrix with ones on the superdiagonal and zeros elsewhere, and
\[
 D(\lambda)=\sqrt{(1+\lambda^2)(4+\lambda^2)}\qquad(0\le\lambda\le\sqrt2).
\]
Since $D^2=4+5\lambda^2+\lambda^4$, differentiation gives
$2DD'=10\lambda+4\lambda^3$, that is,
\[
 D'(\lambda)=\frac{\lambda(5+2\lambda^2)}{D(\lambda)} .
\]
Differentiating again,
\[
\begin{aligned}
 D''&=\frac{(5+6\lambda^2)D-\lambda(5+2\lambda^2)D'}{D^2}
 =\frac{(5+6\lambda^2)D^2-\lambda^2(5+2\lambda^2)^2}{D^3}\\
 &=\frac{2\lambda^6+15\lambda^4+24\lambda^2+20}{D^3}>0,
\end{aligned}
\]
where the numerator was obtained by expanding
$(5+6\lambda^2)(4+5\lambda^2+\lambda^4)-\lambda^2(25+20\lambda^2+4\lambda^4)$. So $D$ is
strictly convex and $D'$ is strictly increasing, from $D'(0)=0$ to
$D'(\sqrt2)=\sqrt2\cdot9/\sqrt{18}=3$.

\begin{theorem}\label{thm:wiener}
\begin{enumerate}[label=\textup{(\alph*)}]
\item $c_2(a)=\frac12(1-a^2)$ for $0\le a\le1$.
\item For $0\le a\le1$,
\[
 3c_3(a)=\min_{0\le\lambda\le\sqrt2}\bigl(D(\lambda)-3a\lambda\bigr).
\]
Equivalently, $c_3$ is given parametrically by
\[
 a=\frac{\lambda(5+2\lambda^2)}{3D(\lambda)},\qquad c_3(a)=\frac{4-\lambda^4}{3D(\lambda)},
 \qquad0\le\lambda\le\sqrt2 .
\]
In particular $c_3(0)=\frac23$, $c_3(1)=0$, $c_3(a)\le\frac{1}{\sqrt2}(1-a^2)$, and
$c_3(a)/(1-a^2)\to\frac1{\sqrt2}$ as $a\to1$. Moreover, the supremum defining $c_3(a)$ is
attained with $T=S$.
\end{enumerate}
\end{theorem}

\begin{remark}
By part (a), $c_2(a)=\nu_2(1-a^2)$. By part (b), $c_3(a)\neq\nu_3(1-a^2)$: the ratio
$c_3(a)/(1-a^2)$ increases strictly from $\frac23$ to $\frac1{\sqrt2}$ (see the end of the
proof). The extremal matrices for $n=3$, given in the proof, have non-constant diagonal, so
they are not M\"obius transforms of the shift.
\end{remark}

\begin{proof}[Proof of Theorem~\ref{thm:wiener}\textup{(a)}]
Let $x=\begin{psmallmatrix}d_1&u\\0&d_2\end{psmallmatrix}$ be a contraction with
$\tau_2(x)=a$, and let $T=\theta E_{12}$ with $|\theta|\le1$. Since $x$ is a contraction,
$|u|^2\le(1-|d_1|^2)(1-|d_2|^2)$. So, by the arithmetic-geometric mean inequality,
\[
 |u|\le1-\tfrac12\bigl(|d_1|^2+|d_2|^2\bigr)\le1-\Bigl|\frac{d_1+d_2}{2}\Bigr|^2=1-a^2 .
\]
Hence $|\tau_2(xT^*)|=\frac12|u\bar\theta|\le\frac12(1-a^2)$. Equality holds for
$x=\begin{psmallmatrix}a&1-a^2\\0&a\end{psmallmatrix}$ and $T=E_{12}$.
\end{proof}

For the proof of part (b) we need two lemmas and a proposition.

\begin{lemma}\label{lem:calc}
For $0\le\lambda\le\sqrt2$,
\[
 \max_{t_1,t_3\in[0,1]}\Bigl[\sqrt{\bigl(\sqrt{1-t_1^2}+\sqrt{1-t_3^2}\bigr)^2+\lambda^2}
 +\lambda(t_1+t_3)\Bigr]=D(\lambda).
\]
\end{lemma}

\begin{proof}
For $A\ge0$ we have $\sqrt{A^2+\lambda^2}=\max_{0\le\theta\le\pi/2}(A\cos\theta+\lambda\sin\theta)$,
by the Cauchy--Schwarz inequality in $\mathbb R^2$. With $A=\sqrt{1-t_1^2}+\sqrt{1-t_3^2}$, the
expression to be maximized becomes
\[
 \max_{0\le\theta\le\pi/2}\Bigl[\bigl(\cos\theta\sqrt{1-t_1^2}+\lambda t_1\bigr)
 +\bigl(\cos\theta\sqrt{1-t_3^2}+\lambda t_3\bigr)+\lambda\sin\theta\Bigr].
\]
For fixed $\theta$, the Cauchy--Schwarz inequality gives
$\cos\theta\sqrt{1-t^2}+\lambda t\le\sqrt{\cos^2\theta+\lambda^2}$, with equality at
$t=\lambda/\sqrt{\cos^2\theta+\lambda^2}\in[0,1]$. Therefore, after maximizing over $t_1$ and
$t_3$ and putting $s=\sin\theta$, the maximum in question equals $\max_{0\le s\le1}k(s)$, where
\[
 k(s)=2\sqrt{1+\lambda^2-s^2}+\lambda s .
\]
The function $k$ is concave, and $k'(s)=-2s/\sqrt{1+\lambda^2-s^2}+\lambda$. So $k'(s)=0$ when
$\sqrt{1+\lambda^2-s^2}=2s/\lambda$, that is, when $s^2=\lambda^2(1+\lambda^2)/(4+\lambda^2)$.
This value lies in $[0,1]$ because $\lambda^2(1+\lambda^2)\le4+\lambda^2$ is equivalent to
$\lambda^4\le4$. A concave function attains its maximum where its derivative vanishes, so the
maximum is $k(s)$ at this point. There $\sqrt{1+\lambda^2-s^2}=2s/\lambda
=2\sqrt{(1+\lambda^2)/(4+\lambda^2)}$ and $\lambda s=\lambda^2\sqrt{(1+\lambda^2)/(4+\lambda^2)}$,
so
\[
 k(s)=(4+\lambda^2)\sqrt{\frac{1+\lambda^2}{4+\lambda^2}}=\sqrt{(1+\lambda^2)(4+\lambda^2)}=D(\lambda).
\]
\end{proof}

The next lemma is a special case of a well known description of triangular contractions. For a
contraction $Y$ we write $D_Y=(I-Y^*Y)^{1/2}$.

\begin{lemma}\label{lem:tri}
Let $d\in\mathbb C$, $b\in M_{1\times2}(\mathbb C)$ and $Y\in M_2(\mathbb C)$, and suppose that
$y=\begin{psmallmatrix}d&b\\0&Y\end{psmallmatrix}$ is a contraction. Then $Y$ is a contraction,
and $b=\sqrt{1-|d|^2}\,\Gamma D_Y$ for some $\Gamma\in M_{1\times2}(\mathbb C)$ with
$\|\Gamma\|\le1$.
\end{lemma}

\begin{proof}
Clearly $Y$ is a contraction. If $|d|=1$, then $b=0$ (the first row of $y$ has norm at
most $1$), and there is nothing to prove. Otherwise consider
\[
 I-y^*y=\begin{pmatrix}1-|d|^2&-\bar d\,b\\-b^*d&I-Y^*Y-b^*b\end{pmatrix}\ge0 .
\]
Taking the Schur complement of the $(1,1)$ entry, we get
$I-Y^*Y-b^*b-\frac{|d|^2}{1-|d|^2}b^*b\ge0$, that is, $b^*b\le(1-|d|^2)D_Y^2$. By Douglas'
lemma \cite{Do66}, $b=\sqrt{1-|d|^2}\,\Gamma D_Y$ with $\|\Gamma\|\le1$.
\end{proof}

\begin{proposition}\label{prop:key}
Let $y\in\T_3$ be a contraction, and let $T\in\T_3^0$ with $\|T\|\le1$. Write $t_i=|y_{ii}|$,
$P=\sqrt{1-t_1^2}$ and $Q=\sqrt{1-t_3^2}$. Then for $0\le\lambda\le\sqrt2$,
\[
 \re\Tr(yT^*)+\lambda t_2\le\sqrt{(P+Q)^2+\lambda^2} .
\]
\end{proposition}

\begin{proof}
Write
$y=\begin{psmallmatrix}d_1&b\\0&Y\end{psmallmatrix}$, where $b\in M_{1\times2}$ and
$Y=\begin{psmallmatrix}d_2&w\\0&d_3\end{psmallmatrix}$. By Lemma~\ref{lem:tri},
$b=P\,\Gamma D_Y$ for some contraction $\Gamma$. Similarly write
$T=\begin{psmallmatrix}0&r\\0&Z\end{psmallmatrix}$ with $r=(p,q)$ and
$Z=\begin{psmallmatrix}0&s\\0&0\end{psmallmatrix}$. The matrix
$G=\begin{psmallmatrix}p&q\\0&s\end{psmallmatrix}$ is a submatrix of $T$, hence a contraction;
in particular $|q|^2\le(1-|p|^2)(1-|s|^2)$, because the determinant of $I-G^*G\ge0$ equals
$(1-|p|^2)(1-|s|^2)-|q|^2$. Multiplying out the block matrices, we get
$\Tr(yT^*)=br^*+w\bar s$. Moreover $br^*=P\,\Gamma D_Yr^*$, and since $\|\Gamma\|\le1$, the
Cauchy--Schwarz inequality gives $|br^*|\le P\|D_Yr^*\|$. Therefore
\begin{equation}\label{eq:first}
 \re\Tr(yT^*)\le P\,\|D_Yr^*\|+|w||s| .
\end{equation}
Put $\delta_2=\sqrt{1-t_2^2}$. Since $Y$ is a contraction,
\[
 I-Y^*Y=\begin{pmatrix}\delta_2^2&-\bar d_2w\\-d_2\bar w&Q^2-|w|^2\end{pmatrix}\ge0 .
\]
The determinant of this matrix is non-negative, so
$\delta_2^2(Q^2-|w|^2)-t_2^2|w|^2\ge0$; as $\delta_2^2+t_2^2=1$, this means $|w|\le\delta_2Q$.
So we can write $|w|=\delta_2Qh$ with $h\in[0,1]$. Put $\bar h=\sqrt{1-h^2}$. Using the matrix
$I-Y^*Y$ above, and estimating the cross term by its absolute value, we get
\[
\begin{aligned}
 \|D_Yr^*\|^2=r(I-Y^*Y)r^*
 &=|p|^2\delta_2^2+|q|^2(Q^2-|w|^2)-2\re(p\bar q\bar d_2w)\\
 &\le|p|^2\delta_2^2+2|p||q|t_2\delta_2Qh+|q|^2Q^2(1-\delta_2^2h^2)\\
 &=\bigl(|p|\delta_2+|q|t_2Qh\bigr)^2+\bigl(|q|Q\bar h\bigr)^2 ;
\end{aligned}
\]
the last equality follows by expanding the square and using $\delta_2^2+t_2^2=1$.
Write $|p|=\cos\alpha$ and $|s|=\cos\beta$ with $\alpha,\beta\in[0,\frac\pi2]$, so that
$|q|\le\sin\alpha\sin\beta$. Both $|p|\delta_2+|q|t_2Qh$ and $|q|Q\bar h$ are non-negative and
non-decreasing functions of $|q|$, so the right side of the last display increases with $|q|$.
Since $|q|$ enters \eqref{eq:first} only through $\|D_Yr^*\|$, the bound can only grow if we
replace $|q|$ by $\sin\alpha\sin\beta$; so we may assume that $|q|=\sin\alpha\sin\beta$. Put
$\eta_1=\cos\alpha$ and $\eta_2=\sin\alpha$, so that $|p|=\eta_1$ and $|q|=\eta_2\sin\beta$. The
norm of a vector $(u_1,u_2)$ with $u_1,u_2\ge0$ equals $\max(u_1\xi_1+u_2\xi_2)$ over the unit
vectors $\xi=(\xi_1,\xi_2)$ with $\xi_1,\xi_2\ge0$. Choose such a $\xi$ for the vector
$\bigl(|p|\delta_2+|q|t_2Qh,\ |q|Q\bar h\bigr)$. Then
\[
 P\|D_Yr^*\|\le P\xi_1\bigl(\eta_1\delta_2+\eta_2\sin\beta\,t_2Qh\bigr)
 +P\xi_2\,\eta_2\sin\beta\,Q\bar h ,
\]
and $|w||s|=\delta_2Qh\cos\beta$. Inserting these into \eqref{eq:first}, adding $\lambda t_2$,
and collecting the terms with $\delta_2$ and with $t_2$, we find that
$\re\Tr(yT^*)+\lambda t_2$ is at most
\[
 F=\delta_2\bigl(P\xi_1\eta_1+Qh\cos\beta\bigr)+t_2\bigl(PQh\sin\beta\,\xi_1\eta_2+\lambda\bigr)
 +PQ\bar h\sin\beta\,\xi_2\eta_2 .
\]
Put $A=P+Q$ and $R=\sqrt{A^2+\lambda^2}$. We must show that $F\le R$.

Now we eliminate $t_2$. Let $m=PQ\sin\beta\,\eta_2$ and $\omega=h\xi_1$; both lie in
$[0,1]$. With $X_0=P\xi_1\eta_1+Qh\cos\beta$ we can write
\[
 F=\delta_2X_0+t_2(m\omega+\lambda)+m\,\bar h\xi_2 .
\]
Since $\xi_2=\sqrt{1-\xi_1^2}$ and
$(1-h\xi_1)^2-(1-h^2)(1-\xi_1^2)=(h-\xi_1)^2\ge0$, and since $1-h\xi_1\ge0$, we have
$\bar h\xi_2\le1-h\xi_1=1-\omega$. Moreover, by the Cauchy--Schwarz inequality and
$\delta_2^2+t_2^2=1$, we have $\delta_2X_0+t_2(m\omega+\lambda)\le\sqrt{X_0^2+(m\omega+\lambda)^2}$.
Hence
\[
 F\le\sqrt{X_0^2+(m\omega+\lambda)^2}+m(1-\omega).
\]
Since $R\ge A\ge PQ\ge m$, the number $R-m(1-\omega)$
is non-negative. Hence $F\le R$ will follow from
$X_0^2+(m\omega+\lambda)^2\le\bigl(R-m(1-\omega)\bigr)^2$. Expanding both sides and using
$R^2=A^2+\lambda^2$, we see that this inequality is equivalent to
\[
 A^2-X_0^2\ge m^2\omega^2+2m\lambda\omega+2Rm(1-\omega)-m^2(1-\omega)^2 ,
\]
and since $m^2\omega^2-m^2(1-\omega)^2=m^2(2\omega-1)$, to
\begin{equation}\label{eq:L}
 L(\omega):=m\bigl[m(2\omega-1)+2\lambda\omega+2R(1-\omega)\bigr]\le A^2-X_0^2 .
\end{equation}

Next we eliminate $\xi$. Put
\[
 E_1=P\eta_1+Q\omega\cos\beta\qquad\text{and}\qquad E_2=P\eta_1\omega+Q\cos\beta .
\]
We claim that $X_0\le\max(E_1,E_2)$. If $\omega>0$, then $\xi_1\in[\omega,1]$ and
$h=\omega/\xi_1$, so $X_0=P\eta_1\xi_1+Q\cos\beta\,\omega/\xi_1$. This is a convex function of
$\xi_1$, and its values at the end points $\xi_1=1$ and $\xi_1=\omega$ are $E_1$ and $E_2$. If
$\omega=0$, then either $\xi_1=0$, and then $X_0=Qh\cos\beta\le E_2$, or $h=0$, and then
$X_0=P\xi_1\eta_1\le E_1$. This proves the claim. Interchanging $(P,\alpha)$ and $(Q,\beta)$
leaves $L$ unchanged and interchanges $E_1$ and $E_2$; so it suffices to prove that
$L(\omega)\le A^2-E_1(\omega)^2$.

Now we eliminate $\omega$. Since $E_1$ is affine in $\omega$, the function
$A^2-E_1(\omega)^2$ is concave; and $L$ is affine. Hence $A^2-E_1(\omega)^2-L(\omega)$ is
concave on $[0,1]$ and attains its minimum at an end point. It remains to check the two end
points.

First let $\omega=1$. Recall that $m=PQ\sin\alpha\sin\beta$. Here
$L(1)=m(m+2\lambda)\le(1+2\sqrt2)m\le4m$, because $m\le1$ and $\lambda\le\sqrt2$. On the other
hand, since $E_1(1)=P\cos\alpha+Q\cos\beta$,
\[
 A^2-E_1(1)^2=P^2\sin^2\alpha+Q^2\sin^2\beta+2PQ(1-\cos\alpha\cos\beta)\ge2m+2m=4m,
\]
because $P^2\sin^2\alpha+Q^2\sin^2\beta\ge2PQ\sin\alpha\sin\beta=2m$ by the inequality between
the arithmetic and geometric means, and $1-\cos\alpha\cos\beta\ge\sin\alpha\sin\beta$ (as
$\cos(\alpha-\beta)\le1$).

Now let $\omega=0$. Here $L(0)=2Rm-m^2$, which increases with $m\in[0,R]$, and
$m\le PQ\sigma$, where $\sigma=\sin\alpha$. Moreover $L(0)$ increases with $R$, and
$R\le R_0=\sqrt{A^2+2}$. Hence $L(0)\le2R_0PQ\sigma-P^2Q^2\sigma^2$. Since $E_1(0)=P\cos\alpha$,
we have $A^2-E_1(0)^2=P^2\sigma^2+2PQ+Q^2$. Therefore it suffices to show that
\[
 g(\sigma)=P^2(1+Q^2)\sigma^2-2R_0PQ\sigma+Q^2+2PQ\ge0\qquad(0\le\sigma\le1).
\]
If $P=0$, then $g(\sigma)=Q^2\ge0$; so let $P>0$. Then $g$ is a quadratic polynomial with
positive leading coefficient, and its reduced discriminant is
\[
 \frac{\Delta}{4}=R_0^2P^2Q^2-P^2(1+Q^2)(Q^2+2PQ).
\]
Substituting $R_0^2=P^2+2PQ+Q^2+2$ and expanding, we get
\[
 \frac{\Delta}{4}=P^2\bigl(P^2Q^2+2PQ^3+Q^4+2Q^2-Q^2-2PQ-Q^4-2PQ^3\bigr)
 =P^2Q\bigl(Q(1+P^2)-2P\bigr).
\]
We consider two cases.

If $Q(1+P^2)\le2P$, then $\Delta\le0$, and $g\ge0$ on the whole real line.

If $Q(1+P^2)>2P$, then $Q>2P/(1+P^2)\ge P$. Hence $(P+Q)^2\ge4P^2$ and
$R_0\ge\sqrt{4P^2+2}$. Moreover $4P^2+2-(1+P^2)^2=1+2P^2-P^4\ge0$ for $0\le P\le1$, so
$R_0\ge1+P^2$. The vertex of $g$ is at $\sigma_0=R_0Q/(P(1+Q^2))$, and, using $1+Q^2\le2$,
then $Q(1+P^2)>2P$, and then $R_0\ge1+P^2$, we get
\[
 \sigma_0=\frac{R_0Q}{P(1+Q^2)}\ge\frac{R_0Q}{2P}>\frac{R_0}{1+P^2}\ge1 .
\]
Hence $g$ is decreasing on $[0,1]$, and we only need to check that $g(1)\ge0$. Put $u=P+Q$ and
$v=PQ$. Then $P^2(1+Q^2)+Q^2+2PQ=u^2+v^2$, so
\[
 g(1)=u^2+v^2-2v\sqrt{u^2+2}.
\]
Since both $u^2+v^2$ and $2v\sqrt{u^2+2}$ are non-negative, $g(1)\ge0$ is equivalent to
$(u^2+v^2)^2\ge4v^2(u^2+2)$. Expanding, this is
$u^4-2u^2v^2+v^4\ge8v^2$, that is, $(u^2-v^2)^2\ge8v^2$. Now $u^2\ge4v\ge v^2$ (because
$u^2-4v=(P-Q)^2$ and $v\le1$), so this is equivalent to $u^2-v^2\ge2\sqrt2\,v$. Finally,
\[
 u^2-v^2-2\sqrt2\,v\ge4v-v^2-2\sqrt2\,v=v\bigl(4-2\sqrt2-v\bigr)\ge0,
\]
because $v\le1<4-2\sqrt2$. This completes the proof.
\end{proof}

\begin{proof}[Proof of Theorem~\ref{thm:wiener}\textup{(b)}]
Let $x\in\T_3$ be a contraction with $\tau_3(x)=a\ge0$, and let
$T\in\T_3^0$ be a contraction. Replacing $T$ by $e^{i\theta}T$, it suffices to estimate
$\re\Tr(xT^*)$. Fix $\lambda\in[0,\sqrt2]$. We have $\re\Tr x=3a$, since $\tau_3(x)=a$ is real, and
$\re\Tr x=\sum_i\re x_{ii}\le t_1+t_2+t_3$. So Proposition~\ref{prop:key} (with $y=x$) and
Lemma~\ref{lem:calc} give
\[
 \re\Tr(xT^*)+3a\lambda\le\re\Tr(xT^*)+\lambda(t_1+t_2+t_3)
 \le\sqrt{(P+Q)^2+\lambda^2}+\lambda(t_1+t_3)\le D(\lambda).
\]
Since this holds for every $\lambda\in[0,\sqrt2]$, we get
$3c_3(a)\le\min_\lambda(D(\lambda)-3a\lambda)$.

The function $\lambda\mapsto D(\lambda)-3a\lambda$ is strictly convex, and its derivative
$D'(\lambda)-3a$ increases from $-3a\le0$ to $3-3a\ge0$. So the minimum is attained at the
unique $\lambda$ with $D'(\lambda)=3a$, that is, $a=\lambda(5+2\lambda^2)/(3D(\lambda))$. At this
$\lambda$,
\[
 D-3a\lambda=D-\lambda D'=\frac{D^2-\lambda^2(5+2\lambda^2)}{D}
 =\frac{4+5\lambda^2+\lambda^4-5\lambda^2-2\lambda^4}{D}=\frac{4-\lambda^4}{D}.
\]
This gives the parametric form. As $\lambda$ runs from $0$ to $\sqrt2$, the number
$a=D'(\lambda)/3$ increases from $0$ to $1$, so every $a\in[0,1]$ occurs exactly once.

Now we show that the bound is attained. Fix $\lambda\in[0,\sqrt2]$ and consider
\[
 y_\lambda=\begin{pmatrix}t&\rho\delta&-\rho^2t_2\\0&t_2&\rho\delta\\0&0&t\end{pmatrix},
\]
where
\[
 t=\frac{\lambda\sqrt{4+\lambda^2}}{2\sqrt{1+\lambda^2}},\quad
 \rho=\frac{\sqrt{4-\lambda^4}}{2\sqrt{1+\lambda^2}},\quad
 t_2=\frac{\lambda\sqrt{1+\lambda^2}}{\sqrt{4+\lambda^2}},\quad
 \delta=\frac{\sqrt{4-\lambda^4}}{\sqrt{4+\lambda^2}} .
\]
These numbers satisfy
\[
 t^2+\rho^2=1,\qquad t_2^2+\delta^2=1,\qquad t\delta=\lambda\rho,\qquad tt_2=\tfrac12\lambda^2 ,
\]
Indeed,
$t^2+\rho^2=\bigl(\lambda^2(4+\lambda^2)+4-\lambda^4\bigr)/\bigl(4(1+\lambda^2)\bigr)=1$, and
$t_2^2+\delta^2=\bigl(\lambda^2(1+\lambda^2)+4-\lambda^4\bigr)/(4+\lambda^2)=1$; the other two are
immediate from the definitions. We claim that
\[
 I-y_\lambda^*y_\lambda=\rho^2\,vv^*,\qquad v=\bigl(1,-\lambda,\tfrac12\lambda^2\bigr)^{T}.
\]
Write $y_\lambda=\begin{psmallmatrix}t&c&e\\0&t_2&c\\0&0&t\end{psmallmatrix}$ with $c=\rho\delta$
and $e=-\rho^2t_2$. The entries of $y_\lambda^*y_\lambda$ on and above the diagonal are
\[
 t^2,\quad tc,\quad te,\quad c^2+t_2^2,\quad ce+t_2c,\quad e^2+c^2+t^2 ,
\]
in the positions $(1,1),(1,2),(1,3),(2,2),(2,3),(3,3)$. Using the four relations, we compute
the corresponding entries of $I-y_\lambda^*y_\lambda$:
\begin{align*}
 (1,1)&:\quad 1-t^2=\rho^2,\\
 (1,2)&:\quad -t\rho\delta=-\rho(t\delta)=-\lambda\rho^2,\\
 (1,3)&:\quad \rho^2tt_2=\tfrac12\lambda^2\rho^2,\\
 (2,2)&:\quad 1-\rho^2\delta^2-t_2^2=\delta^2-\rho^2\delta^2=\delta^2t^2=\lambda^2\rho^2,\\
 (2,3)&:\quad -\rho\delta(t_2-\rho^2t_2)=-\rho\delta t_2t^2=-\rho(t\delta)(tt_2)=-\tfrac12\lambda^3\rho^2,\\
 (3,3)&:\quad 1-\rho^4t_2^2-\rho^2\delta^2-t^2=\rho^2(1-\delta^2-\rho^2t_2^2)
 =\rho^2t_2^2(1-\rho^2)=\rho^2(tt_2)^2=\tfrac14\lambda^4\rho^2 .
\end{align*}
These are exactly the entries $\rho^2v_iv_j$ of $\rho^2vv^*$, which proves the claim. So
$I-y_\lambda^*y_\lambda\ge0$; that is, $y_\lambda$ is a contraction. (The defect
$I-y_\lambda^*y_\lambda$ has rank one for $0\le\lambda<\sqrt2$, and $y_{\sqrt2}=I$.) Further,
\[
 \tau_3(y_\lambda)=\frac{2t+t_2}{3}
 =\frac{\lambda}{3}\Bigl(\frac{\sqrt{4+\lambda^2}}{\sqrt{1+\lambda^2}}+\frac{\sqrt{1+\lambda^2}}{\sqrt{4+\lambda^2}}\Bigr)
 =\frac{\lambda(5+2\lambda^2)}{3D(\lambda)}
\]
and, since $\Tr(y_\lambda S^*)$ is the sum of the two entries of $y_\lambda$ just above the
diagonal,
\[
 \tau_3(y_\lambda S^*)=\frac{2\rho\delta}{3}=\frac{2}{3}\cdot\frac{4-\lambda^4}{2D(\lambda)}
 =\frac{4-\lambda^4}{3D(\lambda)} .
\]
These are exactly the values $a$ and $c_3(a)$ of the parametric form, so the bound is attained
by $x=y_\lambda$ and $T=S$.

The values $c_3(0)=\frac23$ and $c_3(1)=0$ correspond to
$\lambda=0$ (where $D=2$) and $\lambda=\sqrt2$. Next, choosing $\lambda=\sqrt2\,a$ in the
minimum, we get $3c_3(a)\le D(\sqrt2a)-3\sqrt2a^2$. Now
$D(\sqrt2a)=\sqrt{(1+2a^2)(4+2a^2)}$, and the identity
\[
 \tfrac92(1+a^2)^2-(1+2a^2)(4+2a^2)=\tfrac12(1-a^2)^2\ge0
\]
shows that $D(\sqrt2a)\le\frac{3}{\sqrt2}(1+a^2)$. Hence
$3c_3(a)\le\frac{3}{\sqrt2}(1+a^2)-3\sqrt2a^2=\frac{3}{\sqrt2}(1-a^2)$.

Finally, we show that $c_3(a)/(1-a^2)$ is increasing. Put $\mu=\lambda^2$. From the parametric form,
\[
 1-a^2=\frac{9D^2-\lambda^2(5+2\lambda^2)^2}{9D^2}=\frac{36+20\mu-11\mu^2-4\mu^3}{9D^2}
 =\frac{(2-\mu)(4\mu^2+19\mu+18)}{9D^2},
\]
and $4-\lambda^4=(2-\mu)(2+\mu)$. Hence, for $0\le\lambda<\sqrt2$,
\[
 \frac{c_3(a)}{1-a^2}=\frac{3D(\lambda)(2+\mu)}{4\mu^2+19\mu+18}
 =\frac{3\sqrt{(1+\mu)(4+\mu)}\,(2+\mu)}{4\mu^2+19\mu+18}.
\]
At $\mu=0$ this equals $\frac{12}{18}=\frac23$, and as $\mu\to2$ it tends to
$\frac{3\sqrt{18}\cdot4}{72}=\frac1{\sqrt2}$. The logarithmic derivative of the right-hand side
with respect to $\mu$ is
\[
 \frac{1}{2(1+\mu)}+\frac{1}{2(4+\mu)}+\frac{1}{2+\mu}-\frac{8\mu+19}{4\mu^2+19\mu+18}
 =\frac{2\mu^3+15\mu^2+24\mu+20}{2(1+\mu)(4+\mu)(2+\mu)(4\mu^2+19\mu+18)}>0,
\]
so the ratio increases with $\mu$. Since $a$ increases with $\lambda$, the ratio
$c_3(a)/(1-a^2)$ increases strictly from $\frac23$ to $\frac1{\sqrt2}$ as $a$ runs from $0$ to
$1$.
\end{proof}

Now we give sharp Bohr type inequalities for contractions. Recall that $\nu_2=\frac12$ and
$\nu_3=\frac1{\sqrt2}$.

\begin{corollary}\label{cor:bohr-contr}
Let $n\in\{2,3\}$, let $x\in\T_n$ with $\|x\|\le1$, and let $x_1,x_2,\dots$ be contractions in
$\T_n^0$. Put $\alpha_0=\tau_n(x)$ and $\alpha_m=\tau_n(xx_m^*)$ for $m\ge1$. Then
$|\alpha_m|\le c_n(|\alpha_0|)\le\nu_n(1-|\alpha_0|^2)$, and
\begin{enumerate}[label=\textup{(\roman*)}]
\item $\sum_{m\ge0}|\alpha_m|r^m\le1$ for $0\le r\le\frac{1}{1+2\nu_n}$, that is, for
$r\le\frac12$ if $n=2$ and $r\le\sqrt2-1$ if $n=3$;
\item $|\alpha_0|^2+\sum_{m\ge1}|\alpha_m|r^m\le1$ for $0\le r\le\frac{1}{1+\nu_n}$, that is,
for $r\le\frac23$ if $n=2$ and $r\le2-\sqrt2$ if $n=3$;
\item if $\alpha_0=0$, then $\sum_{m\ge1}|\alpha_m|r^m\le1$ for
$0\le r\le\frac{1}{1+c_n(0)}$, that is, for $r\le\frac23$ if $n=2$ and $r\le\frac35$ if $n=3$;
\item if $n=2$, then
$\displaystyle\sum_{m\ge0}|\alpha_m|r^m+\frac{6}{(1+|\alpha_0|)^2}\sum_{m\ge1}|\alpha_m|^2r^{2m}\le1$
for $0\le r\le\frac12$.
\end{enumerate}
All the bounds in \textup{(i)--(iii)}, and the constant $6$ in \textup{(iv)}, are best
possible.
\end{corollary}

\begin{proof}
Put $a=|\alpha_0|$ and $\rho=r/(1-r)$; rotating $x$, we may assume that $\alpha_0=a$. The
estimate $|\alpha_m|\le c_n(a)\le\nu_n(1-a^2)$ is Theorem~\ref{thm:wiener}.

Note that $\sum_{m\ge1}r^m=\rho$, and that $r\le\frac1{1+K}$ is equivalent to $K\rho\le1$ for
any $K>0$.

For the sharpness we use the following data. Given $a$, let $x$ and $T$ be
extremal in Theorem~\ref{thm:wiener}, that is, $\tau_n(x)=a$ and $|\tau_n(xT^*)|=c_n(a)$
(for $n=2$ take $x=\begin{psmallmatrix}a&1-a^2\\0&a\end{psmallmatrix}$ and $T=E_{12}$; for
$n=3$ take $x=y_\lambda$ and $T=S$). With $x_m=T$ for all $m$ we get $|\alpha_m|=c_n(a)$ for all
$m\ge1$.

(i) Since $1-a^2=(1-a)(1+a)\le2(1-a)$, we have
\[
 \sum_{m\ge0}|\alpha_m|r^m\le a+c_n(a)\rho\le a+\nu_n(1-a^2)\rho\le a+2\nu_n(1-a)\rho ,
\]
and the last expression is at most $a+(1-a)=1$ when $2\nu_n\rho\le1$. For the sharpness, let
$2\nu_n\rho>1$. With the data above,
$\sum_m|\alpha_m|r^m-1=(1-a)\bigl(\rho\,c_n(a)/(1-a)-1\bigr)$. As $a\to1$ we have
$c_n(a)/(1-a)=(1+a)\,c_n(a)/(1-a^2)\to2\nu_n$ (for $n=2$ directly, and for $n=3$ by
Theorem~\ref{thm:wiener}), so the bracket tends to $2\nu_n\rho-1>0$. Hence the sum exceeds $1$
for $a$ close to $1$.

(ii) In the same way, $a^2+\sum_{m\ge1}|\alpha_m|r^m\le a^2+\nu_n(1-a^2)\rho$, which is at most
$1$ when $\nu_n\rho\le1$. For the sharpness, let $\nu_n\rho>1$; with the data above the
left-hand side minus $1$ equals $(1-a^2)\bigl(\rho\,c_n(a)/(1-a^2)-1\bigr)$, and the bracket
tends to $\nu_n\rho-1>0$ as $a\to1$.

(iii) If $\alpha_0=0$, then $\sum_{m\ge1}|\alpha_m|r^m\le c_n(0)\rho$, which is at most $1$ when
$c_n(0)\rho\le1$, that is, $r\le1/(1+c_n(0))$. Here $c_2(0)=\frac12$ and $c_3(0)=\frac23$. For
the sharpness take $x=x_m=S$: then $\tau_n(S)=0$ and $\alpha_m=\tau_n(SS^*)=\frac{n-1}{n}=c_n(0)$
for all $m\ge1$, so the sum equals $c_n(0)\rho$, which exceeds $1$ when $r>1/(1+c_n(0))$.

(iv) Let $\Lambda\ge0$ and consider
$\sum_{m\ge0}|\alpha_m|r^m+\Lambda\sum_{m\ge1}|\alpha_m|^2r^{2m}$. This expression increases
with each $|\alpha_m|$ and with $r$, so it is largest when $r=\frac12$ and
$|\alpha_m|=c_2(a)=\frac12(1-a^2)$ for all $m\ge1$. Then $\rho=1$ and
$\sum_{m\ge1}r^{2m}=\frac13$, and the expression equals
$a+\frac12(1-a^2)+\frac{\Lambda}{12}(1-a^2)^2$. Since
$1-a-\frac12(1-a^2)=\frac12(1-a)^2$, this is at most $1$ if and only if
$\frac{\Lambda}{12}(1-a^2)^2\le\frac12(1-a)^2$, that is, $\Lambda(1+a)^2\le6$. So the inequality
holds with $\Lambda=6/(1+a)^2$, and with this choice there is equality for every $a$ when
$x=\begin{psmallmatrix}a&1-a^2\\0&a\end{psmallmatrix}$ and $x_m=E_{12}$. Hence the constant $6$
cannot be increased.
\end{proof}

We end with some remarks on the case $n\ge4$. The argument for the upper bound in
Theorem~\ref{thm:wiener}(b) works for every $n$ and every $\lambda\ge0$, and gives
\[
 n\,c_n(a)\le\sup\bigl\{\re\Tr(yT^*)+\lambda\re\Tr y\bigr\}-na\lambda,
\]
the supremum being taken over all contractions $y\in\T_n$ and $T\in\T_n^0$. If the supremum is
attained at $T=S$, then, by semidefinite duality, it equals
$d_n(\lambda)=\min_L\|S+\lambda I+L\|_1$, the minimum being taken over the strictly lower
triangular matrices $L$. The following observations are numerical only, and have not been
proved: for $n\le5$ the supremum appears to be attained at $T=S$; for $n\ge4$ the optimal $L$
appears to be tridiagonal but not Toeplitz; and $d_n(\lambda)-d_{n-1}(\lambda)$ appears to tend
to $1+\lambda^2/4$, which would be consistent with Wiener's bound $1-a^2$ in the limit
$n\to\infty$.

\begin{question}\label{q:wiener}
Is the supremum $c_n(a)$ attained at $T=S$ for every $n$? What is $c_n(a)$ for $n\ge4$?
\end{question}

\subsection*{Acknowledgements}
The author thanks JK Lakshmipat University, Jaipur, for its support. The author used Claude
Opus 5.5 (Anthropic) for literature search, proof verification and help in writing this paper. The author has checked all the results
and is responsible for the content of the paper.



\begin{thebibliography}{99}

\bibitem{Ar67} W.~B.~Arveson, \emph{Analyticity in operator algebras}, Amer. J. Math.
\textbf{89} (1967), 578--642.

\bibitem{Bo14} H.~Bohr, \emph{A theorem concerning power series}, Proc. London Math. Soc. (2)
\textbf{13} (1914), 1--5.

\bibitem{BD71} F.~F.~Bonsall and J.~Duncan, \emph{Numerical Ranges of Operators on Normed
Spaces and of Elements of Normed Algebras}, London Math. Soc. Lecture Note Ser.~2, Cambridge
Univ. Press, 1971.

\bibitem{Di95} P.~G.~Dixon, \emph{Banach algebras satisfying the non-unital von Neumann
inequality}, Bull. London Math. Soc. \textbf{27} (1995), no.~4, 359--362.

\bibitem{Do66} R.~G.~Douglas, \emph{On majorization, factorization, and range inclusion of
operators on Hilbert space}, Proc. Amer. Math. Soc. \textbf{17} (1966), 413--415.

\bibitem{HdlH92} U.~Haagerup and P.~de la Harpe, \emph{The numerical radius of a nilpotent
operator on a Hilbert space}, Proc. Amer. Math. Soc. \textbf{115} (1992), no.~2, 371--379.

\bibitem{Hig56} G.~Higman, \emph{On a conjecture of Nagata}, Proc. Cambridge Philos. Soc.
\textbf{52} (1956), 1--4.

\bibitem{JOS98a} G.~Ji, T.~Ohwada and K.-S.~Saito, \emph{Certain structure of subdiagonal
algebras}, J. Operator Theory \textbf{39} (1998), no.~2, 309--317.

\bibitem{JOS98b} G.~Ji, T.~Ohwada and K.-S.~Saito, \emph{Triangular forms of subdiagonal
algebras}, Hokkaido Math. J. \textbf{27} (1998), no.~3, 545--552. 

\bibitem{KP18} I.~R.~Kayumov and S.~Ponnusamy, \emph{Improved version of Bohr's inequality},
C. R. Math. Acad. Sci. Paris \textbf{356} (2018), no.~3, 272--277.

\bibitem{LS22} S.~Lata and D.~Singh, \emph{Bohr's inequality for non-commutative Hardy spaces},
Proc. Amer. Math. Soc. \textbf{150} (2022), no.~1, 201--211.

\bibitem{Na52} M.~Nagata, \emph{On the nilpotency of nil-algebras}, J. Math. Soc. Japan
\textbf{4} (1952), 296--301.

\bibitem{PPS02} V.~I.~Paulsen, G.~Popescu and D.~Singh, \emph{On Bohr's inequality}, Proc.
London Math. Soc. (3) \textbf{85} (2002), 493--512.

\bibitem{PS04} V.~I.~Paulsen and D.~Singh, \emph{Bohr's inequality for uniform algebras}, Proc.
Amer. Math. Soc. \textbf{132} (2004), no.~12, 3577--3579. 

\bibitem{PVW20} S.~Ponnusamy, R.~Vijayakumar and K.-J.~Wirths, \emph{New inequalities for the
coefficients of unimodular bounded functions}, Results Math. \textbf{75} (2020), Paper No.~107.

\bibitem{Po07} G.~Popescu, \emph{Multivariable Bohr inequalities}, Trans. Amer. Math. Soc.
\textbf{359} (2007), 5283--5317.

\bibitem{RR00} H.~Radjavi and P.~Rosenthal, \emph{Simultaneous Triangularization},
Universitext, Springer-Verlag, New York, 2000.

\bibitem{SW97} K.-S.~Saito and Y.~Watatani, \emph{Subdiagonal algebras for subfactors II
(finite dimensional case)}, Canad. Math. Bull. \textbf{40} (1997), no.~2, 254--256.

\end{thebibliography}
\end{document}